\documentclass[11pt,a4paper]{article}
\usepackage[width=151mm,height=233mm,centering]{geometry}
\usepackage{amsmath,amssymb,amsthm}
\usepackage{enumitem,needspace}
\usepackage{microtype}
\usepackage[colorlinks,bookmarksopen,bookmarksnumbered,citecolor=blue,linkcolor=red,urlcolor=blue]{hyperref}
\hypersetup{pdftitle={Multicolour oriented and directed Ramsey numbers of oriented trees},
  pdfauthor={Junying Lu and Yaojun Chen},pdfkeywords={oriented tree, directed path, Ramsey number, independent set}}

\newtheorem{theorem}{Theorem}
\newtheorem{lemma}{Lemma}
\newtheorem{proposition}{Proposition}
\newtheorem{corollary}{Corollary}

\setlist[enumerate]{label=\textup{(\roman*)},leftmargin=2em,topsep=4pt,itemsep=3pt,parsep=0pt}
\allowdisplaybreaks[2]
\usepackage[noesvect,overrightarrow,overleftrightarrow,old-arrows]{overarrows}
\newcommand{\bK}{\overleftrightarrow*{K}\!}
\newcommand{\dP}{\overrightarrow*{P}}

\makeatletter
\def\rightharpoonfill@{\arrowfill@\relbar\relbar\rightharpoonup}
\newcommand\rbjt{\mathpalette{\overarrow@\rightharpoonfill@}}
\makeatother
\newcommand{\dbjt}{\overleftrightarrow}
\newcommand{\supp}{\operatorname{supp}}

\begin{document}
\title{\bfseries\Large Multicolour oriented and directed Ramsey numbers\\of oriented trees}
\author{Junying Lu$^1$ and Yaojun Chen$^{2,}$\thanks{Corresponding author. Email: yaojunc@nju.edu.cn.}\\[2mm]
{\small $^1$School of Mathematics and Statistics, Nanjing University of Science and Technology,}\\[-1mm]
{\small Nanjing 210094, P.R. China}\\
{\small $^2$School of Mathematics, Nanjing University, Nanjing 210093, P.R. China}}
\date{}
\maketitle

\begin{abstract}
The $k$-colour oriented Ramsey number $\rbjt{r}(H,k)$ of an oriented graph $H$ is the smallest integer $N$ such that every $k$-arc-coloured tournament on $N$ vertices contains a monochromatic copy of $H$. The $k$-colour directed Ramsey number $\dbjt{r}(H,k)$ of an oriented graph $H$ is the smallest integer $N$ such that every $k$-arc-coloured complete directed graph on $N$ vertices contains a monochromatic copy of $H$. Let $\ell(T)$ be the length of the longest directed subpath in an oriented tree $T$.
Buci\'c, Letzter and Sudakov (JCT-B, 2019) showed that $\rbjt{r}(P,k)=\Theta_k\bigl((|P|-1)\ell(P)^{k-1}\bigr)$ for an oriented path $P$, and asked whether $\rbjt{r}(T,k)$ and $\dbjt{r}(T,k)$ can be determined by $|T|$ and $\ell(T)$ for any oriented tree $T$. In this paper, we show that $\rbjt{r}(T,k)=\Theta_k\bigl((|T|-1)\ell(T)^{k-1}\bigr)$ for $k\ge 1$ and $\dbjt{r}(T,k)=\Theta_k\bigl((|T|-1)\ell(T)^{k-2}\bigr)$ for $k\ge 2$, which  answer their question affirmatively. Moreover, we obtain asymmetric bounds for both Ramsey numbers. Finally, given a nontrivial oriented tree $T$, we prove a weighted version of the inequality $\alpha(D)\ge |D|/(24(|T|-1))$ for every $T$-free digraph $D$.


\end{abstract}

{\small\noindent\textit{2020 Mathematics Subject Classification:} 05C20, 05D10, 05C55\\[1mm]
\par}

\section{Introduction}
All digraphs considered in this paper are finite. For a positive integer $k$, let $[k]=\{1,\ldots,k\}$. A digraph $D$ is a pair $D=(V(D),E(D))$, where $V(D)$ is a set of vertices and $E(D)$ is the set of arcs of $D$ such that $E(D)\subseteq V(D)\times V(D)$, with no loops.  We write $|D|=|V(D)|$ and $e(D)=|E(D)|$. An \emph{oriented graph} $D$ is a digraph in which $(u, v) \in E(D)$ implies $(v, u) \notin E(D)$ for every $u, v \in V(D)$. The \emph{underlying graph} of a digraph $D$, denoted by $\underline D$, is the simple graph with vertex set $V(D)$ in which two distinct vertices $u$ and $v$ are adjacent if and only if at least one of $uv$ and $vu$ is an arc of $D$. The chromatic number and the independence number of $D$, denoted by $\chi(D)$ and $\alpha(D)$, are the chromatic number and the independence number of $\underline{D}$, respectively. An oriented tree is an orientation of a tree. A tournament is an orientation of a complete graph.

Given oriented graphs $H_1,\ldots,H_k$, each with at least one arc, the \emph{oriented Ramsey number} $\rbjt{r}(H_1,\ldots,H_k)$ is the smallest integer $N$ such that every $k$-arc-coloured tournament on $N$ vertices contains a copy of $H_i$ in colour $i$ for some $i\in[k]$.  When $H_1=\cdots=H_k=H$, we write $\rbjt{r}(H,k)$. Since a transitive tournament contains no directed cycle, $\rbjt{r}(H_1,\ldots,H_k)$ exists only when each $H_i$ is acyclic.

Let $TT_n$ be a transitive tournament on $n$ vertices. It is shown in \cite{Erdos} that 
\begin{equation*}
\rbjt{r}(TT_n,1)\le 2^{n-1},    
\end{equation*}
and its exact value is far from being known.

Note that every acyclic oriented graph on $n$ vertices is a subgraph of $TT_n$. If all $H_i$ are acyclic and $h_i=|H_i|$, then the ordinary multicolour Ramsey theorem gives the trivial upper bound
\[
        \rbjt{r}(H_1,\ldots,H_k)
        \le
        R\bigl(2^{h_1-1},\ldots,2^{h_k-1}\bigr),
\]
where $R(\cdot)$ denotes the ordinary multicolour Ramsey number.  This bound may be far too large for sparse acyclic oriented graphs, such as oriented trees.

A classical result is the case of directed paths.  The Gallai--Hasse--Roy--Vitaver theorem states that every directed graph whose underlying graph has chromatic number at least $n$ contains a directed path on $n$ vertices. 
\begin{theorem}[Gallai \cite{Gallai}, Hasse \cite{Hasse}, Roy \cite{Roy}, Vitaver \cite{Vitaver}]\label{thm:ghrv}
For any digraph $D$, if $\chi(D)\ge n$, then $D$ contains a directed path with at least $n$ vertices.
\end{theorem}

Let $\dP_n$ denote the directed path on $n\ge2$ vertices. Using Theorem \ref{thm:ghrv}, Chv\'atal \cite{Chvatal} showed that every $k$-arc-coloured digraph $D$ with $\chi(D)>(n-1)^k$ contains a monochromatic $\dP_n$. For tournaments, this implies that $\rbjt{r}(\dP_n,k)\le(n-1)^k+1$. Gy\'arf\'as and Lehel \cite{Gyarfas} independently proved this upper bound and showed that equality holds.

For an arbitrary oriented tree, or even for an arbitrary oriented path, it is difficult to determine its multicolour oriented Ramsey number.

Buci\'c, Letzter and Sudakov \cite{BLS} proved that, for every fixed $k$, there exists a constant $c_k$ such that
\[
 \rbjt{r}(T_1,\ldots,T_k)\le c_k\prod_{i=1}^k|T_i|
\]
for any nontrivial oriented trees $T_1,\ldots,T_k$. In particular, $\rbjt{r}(T,k)\le c_k|T|^k$. For a nontrivial oriented path $P$, they obtained a sharper estimate
\[
  \rbjt{r}(P,k)
  =
  \Theta_k\bigl((|P|-1)\ell(P)^{k-1}\bigr),
\]
where $\ell(P)$ is the maximum number of edges in a directed subpath of $P$. They also proved an asymmetric version for oriented paths. Buci\'c, Letzter and Sudakov \cite{BLS} asked whether an analogous dependence on the order and the longest directed subpath holds for arbitrary oriented trees.

For a nontrivial oriented tree $T$, let $\ell(T)$ denote the maximum number of edges in a directed path of $T$. We answer the above question in the affirmative, even when the trees in different colours are distinct.

\begin{theorem}\label{thm:oriented}
Let $k\ge1$ and let $T_1,\ldots,T_k$ be nontrivial oriented trees. For $i\in[k]$, let $m_i=|T_i|-1$ and $\lambda_i=\ell(T_i)$. Then
\[
  \rbjt{r}(T_1,\ldots,T_k)
  \le 2^{12k}k!\left(\prod_{i=1}^k\lambda_i\right)
  \max_{i\in[k]}\frac{m_i}{\lambda_i}.
\]
In particular, $\rbjt{r}(T,k)\le 2^{12k}k!(|T|-1)\ell(T)^{k-1}$ for every nontrivial oriented tree $T$.
\end{theorem}

For fixed $k$, the upper bound in Theorem \ref{thm:oriented} is best possible up to a constant factor, as we shall see in Section \ref{sec:directed}. In particular, $\rbjt{r}(T,k)=\Theta_k\bigl((|T|-1)\ell(T)^{k-1}\bigr)$.

Let $\bK_N$ denote the complete directed graph on $N$ vertices, where both arcs $xy$ and $yx$ are present for every pair of distinct vertices.  For oriented graphs $H_1,\ldots,H_k$, define the \emph{directed Ramsey number} $\dbjt{r}(H_1,\ldots,H_k)$ to be the smallest integer $N$ such that every $k$-colouring of the arcs of $\bK_N$ contains a copy of $H_i$ in colour $i$ for some $i\in[k]$.  The two opposite arcs between a pair of vertices may receive different colours.  When $H_1=\cdots=H_k=H$, write $\dbjt{r}(H,k)$.

Buci\'c, Letzter and Sudakov \cite{BLS} proved that, for every $k\ge2$, there exists a constant $c_k$ such that all nontrivial oriented trees $T_1,\ldots,T_k$ satisfy
\[
  \dbjt{r}(T_1,\ldots,T_k)\le c_k\sum_{i=1}^k\prod_{j\ne i}|T_j|.
\]
In particular, $\dbjt{r}(T_1,T_2)=O(|T_1|+|T_2|)$ and $\dbjt{r}(T,k)=O_k(|T|^{k-1})$. The latter bound is best possible up to a constant factor if only the order of $T$ is specified. They also asked whether a stronger bound can be obtained by taking into account the length of a longest directed subpath. We answer this question as follows.

\begin{theorem}\label{thm-3}
Let $k\ge2$ and let $T_1,\ldots,T_k$ be nontrivial oriented trees. For $i\in[k]$, let $m_i=|T_i|-1$ and $\lambda_i=\ell(T_i)$. Then
\[
  \dbjt{r}(T_1,\ldots,T_k)
  \le 2^{12k}k!\left(\prod_{i=1}^k\lambda_i\right)
  \max_{1\le p<q\le k}\frac{m_p+m_q}{\lambda_p\lambda_q}.
\]
In particular, $\dbjt{r}(T,k)\le 2^{12k+1}k!(|T|-1)\ell(T)^{k-2}$ for every nontrivial oriented tree $T$.
\end{theorem}

In Section \ref{sec:directed}, we prove that $\dbjt{r}(T,k)\ge 1+(|T|-1)\ell(T)^{k-2}/(k-1)$. Consequently, $\dbjt{r}(T,k)=\Theta_k\bigl((|T|-1)\ell(T)^{k-2}\bigr)$ for $k\ge2$. We also show that the asymmetric bound in Theorem \ref{thm-3} need not be tight up to a constant factor.

Buci\'c, Letzter and Sudakov \cite{BLS} also asked whether every digraph $D$ of order $N$ containing no copy of a given oriented tree of order $n\ge2$ has an independent set of size $\Omega(N/n)$. Deleting one arc from each pair of opposite arcs preserves the underlying graph and cannot create a copy of the tree. Hence the result of Fan, Lu and Chen \cite{FLC} implies that $\chi(D)=O(n\log n)$ and thus $\alpha(D)=\Omega(N/(n\log n))$.
The following theorem establishes the desired lower bound on $\alpha(D)$.

\begin{theorem}\label{thm:independent}
Let $T$ be an oriented tree with $m\ge1$ edges. If a digraph $D$ contains no copy of $T$, then
\[
\alpha(D)\ge\frac{|D|}{24m}.
\]
\end{theorem}

The remainder of this paper is organized as follows. In Section \ref{sec-P}, we introduce some notation and preliminary results. In Section \ref{sec:weights}, we prove Theorem \ref{thm:independent}. In Section \ref{sec:two}, we consider the case of two colours in a complete directed graph. We prove Theorems \ref{thm:oriented} and \ref{thm-3} in Section \ref{sec:upper} and establish the corresponding lower bounds in Section \ref{sec:directed}.

\section{Preliminaries}\label{sec-P}

For $v\in V(D)$, let $N_D^+(v)$ and $N_D^-(v)$ be the sets of out-neighbours and in-neighbours of $v$, respectively, and let $d_D^\pm(v)=|N_D^\pm(v)|$. For $U\subseteq V(D)$, let $D[U]$ denote the subdigraph of $D$ induced by $U$. The converse of $D$ is obtained by reversing all the arcs of $D$.

Let $T$ be an oriented tree with a specified root. The depth of a vertex in $T$ is its distance from the root in $\underline T$, and the height of $T$ is the maximum depth of its vertices. If all the arcs of $T$ are directed away from the root, then $T$ is called an \emph{out-directed tree}. Similarly, if all the arcs are directed towards the root, then $T$ is called an \emph{in-directed tree}. In either case, the height of $T$ is $\ell(T)$.

The height can be much larger than $\ell(T)$ for every choice of the root, as an alternating path shows. We use the decomposition in the proof of Lemma 3.6 in \cite{BLS}.

\begin{lemma}\label{lem:reduction}
Let $T$ be an oriented tree with $m\ge1$ edges and let $D$ be a digraph of order $N\ge1$ with $e(D)\ge 2Nd$, where $d>m$. If $D$ contains no copy of $T$, then there exist a set $U\subseteq V(D)$ with $|U|\ge d-m$ and a nontrivial out-directed or in-directed subtree $R$ of $T$ such that $D[U]$ contains no copy of $R$.
\end{lemma}

\begin{proof}
Form a bipartite graph on two copies of $V(D)$ by joining the first copy of $x$ to the second copy of $y$ for each arc $xy$ of $D$. Successively delete vertices of degree less than $d$. If all vertices were deleted, fewer than $2Nd$ edges would have been removed. Thus there are nonempty, possibly overlapping subsets $X,Y$ of $V(D)$ such that
\[
|N_D^+(x)\cap Y|\ge d \quad\text{and}\quad |N_D^-(y)\cap X|\ge d
\]
for all $x\in X$ and $y\in Y$.

We first choose an arbitrary vertex $r$ of $T$ and take the maximal out-directed subtree rooted at $r$. After deleting the vertices of this subtree, we root each remaining component at its unique vertex adjacent in $T$ to the deleted subtree. In each such component, we take the maximal in-directed subtree rooted at its root. We continue in this way, alternating between out-directed and in-directed subtrees. If a subtree consists of a single vertex, we assign it the type specified at that step. By maximality, every arc joining two of the resulting subtrees is directed from an in-directed subtree to an out-directed subtree.

We now try to embed the subtrees in the order in which they were chosen. For each subtree $R$, let $U$ be the set of vertices available for embedding $R$. For the first subtree, we take $U=Y$. For each subsequent subtree, let $v$ be the unique vertex already embedded that is adjacent in $T$ to the root of $R$. If $R$ is in-directed, then $v$ has been mapped to some $y\in Y$, and $U$ consists of the unused vertices of $N_D^-(y)\cap X$. Similarly, if $R$ is out-directed, then $v$ has been mapped to some $x\in X$, and $U$ consists of the unused vertices of $N_D^+(x)\cap Y$.

By the choice of $U$, any copy of $R$ in $D[U]$ extends the current embedding. Since $D$ contains no copy of $T$, the procedure must fail at some step. At the first such step, $D[U]$ contains no copy of $R$. As at most $m$ vertices have been used, we have $|U|\ge d-m>0$. Hence $R$ is nontrivial, as desired.
\end{proof}

\section{Digraphs with a forbidden oriented tree}\label{sec:weights}
In this section, we study digraphs containing no copy of a given oriented tree. We first use the minimax theorem to construct vertex weights for an embedding argument.
The \emph{convex hull} of a nonempty set $S\subseteq\mathbb R^p$ consists of all vectors of the form $\sum_{i=1}^s\lambda_i x_i$, where $s$ is a positive integer, $x_i\in S$ and $\lambda_i\ge0$ for all $i\in[s]$, and $\sum_{i=1}^s\lambda_i=1$. A \emph{polytope} is the convex hull of a finite set of points.

\begin{lemma}[von Neumann \cite{Neumann}]\label{lem:minimax}
Let $X\subseteq\mathbb R^p$ and $Y\subseteq\mathbb R^q$ be nonempty convex polytopes and let $f:\mathbb R^p\times\mathbb R^q\to\mathbb R$ be bilinear. Then
\[
 \max_{y\in Y}\min_{x\in X} f(x,y)
 =\min_{x\in X}\max_{y\in Y} f(x,y).
\]
\end{lemma}

For functions $w,c$ on $V(D)$, let $w\cdot c=\sum_{v\in V(D)}w(v)c(v)$. We use $z(A)=\sum_{v\in A}z(v)$ and $\supp(z)=\{v:z(v)>0\}$. Inequalities between functions are understood pointwise. 

\begin{lemma}\label{lem:alternative}
Let $D$ be a digraph, let $w,c$ be nonnegative functions on $V(D)$ and let $0<r\le w\cdot c$ and $s>0$. There exist nonnegative functions $z,c'$ such that
\begin{equation}\label{eq:step}
 z+c'\le c,\quad w\cdot z=r\quad\text{and}\quad w\cdot c'>w\cdot c-2r,
\end{equation}
and at least one of the following holds.
\begin{enumerate}
\item $z(N_D^+(v))\ge s$ for every $v\in\supp(c')$.
\item $\sum_{uv\in E(D)}w(u)z(u)z(v)<sr$. Moreover, if $w\equiv1$, then $z(N_D^-(v))<s$ for every $v\in\supp(c')$.
\end{enumerate}
\end{lemma}

\begin{proof}
Let $X=\{x:0\le x\le c,\ w\cdot x=r\}$ and $f(x,y)=\sum_{uv\in E(D)}w(u)x(u)y(v)$. The polytope $X$ contains $rc/(w\cdot c)$. More generally, if $B\subseteq V(D)$ and $a=\sum_{v\in B}w(v)c(v)\ge r$, then the function equal to $rc/a$ on $B$ and zero elsewhere belongs to $X$.

By Lemma \ref{lem:minimax}, either some $z\in X$ satisfies $f(x,z)\ge sr$ for all $x\in X$, or some $z\in X$ satisfies $f(z,y)<sr$ for all $y\in X$. In the first case let $B=\{v:z(N_D^+(v))<s\}$. No $x\in X$ is supported on $B$, since then $f(x,z)=\sum_v w(v)x(v)z(N_D^+(v))<sr$.
In the second case $f(z,z)<sr$. If $w\equiv1$, let $B=\{v:z(N_D^-(v))\ge s\}$. No $y\in X$ is supported on $B$, since then $f(z,y)=\sum_v y(v)z(N_D^-(v))\ge sr$. If $w\not\equiv1$, take $B=\emptyset$.

In either case $\sum_{v\in B}w(v)c(v)<r$. Taking $c'=c-z$ outside $B$ and $c'=0$ on $B$ proves \eqref{eq:step} and the corresponding assertion.
\end{proof}

In the embedding argument, we shall use the functions $z$ obtained in successive applications of the preceding lemma as vertex weights. We start with $c\equiv1$ and take the function $c'$ obtained at each step as $c$ in the next step. Since $z+c'\le c$ at each step, the total weight assigned to each vertex is at most one.

The following lemma shows how the bound on the total weight at each vertex allows us to choose distinct vertices.

\begin{lemma}\label{lem:selection}
Let $q,g,t$ be positive integers with $g\le t$ and let $a>0$. Let $B$ be a subset of a finite set $V$. Suppose that $y_1,\ldots,y_t$ are nonnegative functions on $V$ with $\sum_{i=1}^t y_i(v)\le1$ for every $v\in V$. We wish to choose $q$ distinct vertices of $V\setminus B$ in at most $g$ successive groups of prescribed sizes.

Initially, the vertices of $B$ are regarded as used. We use $y_t,\ldots,y_1$ in this order. At each attempt with $y_i$, we have a set $A\subseteq V$ of candidates for the next vertex. This set may depend on $i$ and on the preceding choices. If possible, we choose an unused vertex in $A\cap\supp(y_i)$ and mark it as used. We continue with $y_i$ until the current group is complete or no such vertex is available. In either case, we pass to the next function, continuing the same group if it is incomplete.

Suppose that $y_i(A)\ge a$ at every attempt, before used vertices are excluded. If $|B|+q-1<(t-g+1)a$, then all $q$ choices can be made.
\end{lemma}

\begin{proof}
Suppose that fewer than $q$ vertices have been chosen after all $t$ functions have been used. Let $U$ consist of $B$ and the vertices chosen. At most $g-1$ groups have been completed. Thus for at least $t-g+1$ indices $i$, we stopped using $y_i$ because no unused vertex was available. At the last attempt with each such $y_i$, we had $A\cap\supp(y_i)\subseteq U$, so $y_i(U)\ge y_i(A)\ge a$. Hence
\[
 (t-g+1)a\le\sum_{i=1}^t y_i(U)=\sum_{v\in U}\sum_{i=1}^t y_i(v)\le |U|\le |B|+q-1,
\]
a contradiction.
\end{proof}

For the rest of this section and the next, let $1\le h\le m$ be integers.

\begin{lemma}\label{lem:forward}
Let $T$ be a rooted oriented tree with at most $m$ edges and height at most $h$. Let $D$ be a digraph and $t>h$ an integer. Suppose that nonnegative functions $c_1,\ldots,c_{t+1}$ and $y_1,\ldots,y_t$ on $V(D)$ satisfy $c_1\le1$, $c_{t+1}\not\equiv0$ and $y_i+c_{i+1}\le c_i$ for $1\le i\le t$. If, for every $i\in[t]$ and $v\in\supp(c_{i+1})$,
\[
 y_i(N_D^+(v))\ge\frac{m}{t-h}\quad\text{and}\quad y_i(N_D^-(v))\ge\frac{m}{t-h},
\]
then $D$ contains a copy of $T$. For an out-directed tree only the first inequality is required, and for an in-directed tree only the second is required.
\end{lemma}

\begin{proof}
We map the root to a vertex $u\in\supp(c_{t+1})$. If $|T|=1$, we are done. We embed the remaining vertices in order of increasing depth, with one group for each level, using the procedure in Lemma \ref{lem:selection} with $B=\{u\}$. For a child whose parent has image $v$, the candidate set is $N_D^+(v)$ if the arc is directed towards the child and $N_D^-(v)$ otherwise.

At each attempt with $y_i$, we have $v\in\supp(c_{i+1})$. Indeed, either $v=u$ and $c_{t+1}\le c_{i+1}$, or $v$ was chosen at an earlier level using some $y_j$ with $j>i$, in which case $y_j\le c_j\le c_{i+1}$. Thus the candidate set has $y_i$-weight at least $m/(t-h)$.

Since $\sum_{i=1}^t y_i\le c_1\le1$ and $|T|-1\le m<(t-h+1)m/(t-h)$, Lemma \ref{lem:selection} with $q=|T|-1$, $g=h$ and $a=m/(t-h)$ ensures that the embedding can be completed.
\end{proof}

\begin{lemma}\label{lem:weighted}
Let $T$ be a rooted oriented tree with at most $m$ edges and height at most $h$. Suppose that a digraph $D$ contains no copy of $T$ and that $w$ is a nonnegative function on $V(D)$ with $w(V(D))>0$. For any integer $t>h$, let $r=w(V(D))/(4t)$. Then there is a function $x:V(D)\to[0,1]$ with $w\cdot x=r$ such that
\begin{equation}\label{eq:sparse}
 \sum_{uv\in E(H)}w(u)x(u)x(v)<\frac{m}{t-h}r,
\end{equation}
where $H$ is either $D$ or its converse.
\end{lemma}

\begin{proof}
Starting with $c_1\equiv1$, apply Lemma \ref{lem:alternative} alternately to $D$ and its converse with $s=m/(t-h)$. At step $j$, we take $c=c_j$ and denote the resulting functions $z$ and $c'$ by $z_j$ and $c_{j+1}$, respectively. By \eqref{eq:step}, $w\cdot c_{j+1}>w(V(D))-2jr$. Hence $w\cdot c_{j+1}>2r$ for $j<2t$. Thus all $2t$ steps are possible and $w\cdot c_{2t+1}>0$.

If \textup{(ii)} holds at any step, take $x=z_j$ and let $H$ be the digraph used at that step. Otherwise, for $1\le i\le t$, let $y_i=z_{2i-1}+z_{2i}$. Then $y_i+c_{2i+1}\le c_{2i-1}$. For every $v\in\supp(c_{2i+1})\subseteq\supp(c_{2i})$, we have $z_{2i-1}(N_D^+(v))\ge s$ and $z_{2i}(N_D^-(v))\ge s$. Lemma \ref{lem:forward} applied to the functions $c_1,c_3,\ldots,c_{2t+1}$ and $y_1,\ldots,y_t$ now yields a copy of $T$, a contradiction.
\end{proof}

\begin{corollary}\label{lem:sparse}
Let $T$ be a rooted oriented tree with at most $m$ edges and height at most $h$. If a digraph $D$ of order $N\ge1$ contains no copy of $T$, then there is a set $U\subseteq V(D)$ such that
\[
 |U|>\frac{N}{12h}
 \quad\text{and}\quad
 d_{D[U]}^+(v)+d_{D[U]}^-(v)\le\frac{6m}{h}\quad(v\in U).
\]
\end{corollary}

\begin{proof}
Take $t=2h$ and $w\equiv1$ in Lemma \ref{lem:weighted}. Choose each vertex $v$ independently with probability $x(v)$, and let $S$ be the resulting set. Then $\mathbb E|S|=r=N/(8h)$ and $\mathbb E e(D[S])<mr/h$ by \eqref{eq:sparse}. Delete all vertices of total degree greater than $6m/h$ in $D[S]$. Since the sum of the total degrees is $2e(D[S])$, the remaining set $U$ satisfies $\mathbb E|U|\ge r-h\mathbb E e(D[S])/(3m)>2r/3=N/(12h)$.
\end{proof}

We now prove the following stronger form of Theorem \ref{thm:independent}. Let $T$ be an oriented tree with $m\ge1$ edges and let $D$ be a digraph containing no copy of $T$. For every nonnegative function $w$ on $V(D)$, there is an independent set $I$ in $D$ such that
\[
 w(I)\ge\frac{w(V(D))}{24m}.
\]

\begin{proof}
We may assume that $w(V(D))>0$. We root $T$ at an arbitrary vertex and take $h=m$ and $t=3m$ in Lemma \ref{lem:weighted}. Then $r=w(V(D))/(12m)$ and the right hand side of \eqref{eq:sparse} is $r/2$.

We choose each vertex $v$ independently with probability $x(v)$ and let $S$ be the resulting set. We delete from $S$ the tail of every arc of $H[S]$. The remaining set $I$ is independent in both $H$ and $D$. Since $w(S)-w(I)\le\sum_{uv\in E(H[S])}w(u)$, we have
\[
 \mathbb E w(I)\ge r-\sum_{uv\in E(H)}w(u)x(u)x(v)>\frac r2=\frac{w(V(D))}{24m}.
\]
This proves the weighted bound. Taking $w\equiv1$, we obtain Theorem \ref{thm:independent}.
\end{proof}

\section{Two colours in a complete directed graph}\label{sec:two}

\begin{lemma}\label{lem:two}
Let $R$ and $S$ be two trees, each out-directed or in-directed, with at most $m$ edges and height at most $h$. Let $d\ge0$ and let $D$ be obtained from $\bK_N$ by deleting at most $d$ incoming and at most $d$ outgoing arcs at each vertex. If $N\ge256(m+hd)$, then every red and blue colouring of the arcs of $D$ contains a red $R$ or a blue $S$.
\end{lemma}

\begin{proof}
By reversing the arcs of $D$, $R$ and $S$ simultaneously if necessary, we may assume that $R$ is out-directed. Let $D_1$ and $D_2$ be the red and blue spanning subdigraphs, respectively. Let $s=m/h$ and $r=N/(8h)\ge32(s+d)$.

Starting with $c_1\equiv1$, apply Lemma \ref{lem:alternative} to $D_1$ with $w\equiv1$ for $4h$ steps. At step $i$, we take $c=c_i$ and denote the resulting functions $z$ and $c'$ by $z_i$ and $c_{i+1}$, respectively. As $c_{i+1}(V(D))>N-2ir$, all steps are possible and $c_{4h+1}\not\equiv0$.

Call a step red in case \textup{(i)} and blue otherwise. At a red step every $v\in\supp(c_{i+1})$ satisfies $z_i(N_{D_1}^+(v))\ge s$. At a blue step every such $v$ satisfies
\[
 z_i(N_{D_2}^-(v))\ge r-s-d-1\ge 7r/8,
\]
since $z_i(N_{D_1}^-(v))<s$ and the missing incoming arcs and $v$ itself account for at most $d+1$.

Choose $2h$ steps of the same colour and retain the corresponding pairs $(c_i,z_i)$ together with $c_{4h+1}$. For $1\le i<j\le 4h+1$, we have $z_i+c_j\le c_i$ and $\operatorname{supp}(c_j)\subseteq\operatorname{supp}(c_{i+1})$. Thus, after renumbering the retained functions in order, we still have $z_i+c_{i+1}\le c_i$ for each $i\in[2h]$, and the corresponding neighbourhood bound holds for every $v\in\operatorname{supp}(c_{i+1})$. For red steps Lemma \ref{lem:forward} yields a red $R$. For blue steps it yields a blue $S$ if $S$ is in-directed, since $7r/8\ge s$.

It remains to consider the case where the selected steps are blue and $S$ is out-directed. Let $b$ be the height of $S$ and let $n_j$ be the number of vertices at depth $j$. We use the procedure in Lemma \ref{lem:selection} with $B=\emptyset$ and $z_{2h},\ldots,z_1$ to choose pairwise disjoint sets $P_b,\ldots,P_0$ of sizes $2n_b,\ldots,2n_0$, respectively, one group for each set. For $P_b$, the candidate set is $V(D)$ and has $z_i$-weight $r$ for every $i$. For $j<b$, the candidates for $P_j$ are the vertices with at least $n_{j+1}$ blue out-neighbours in $P_{j+1}$.

Whenever we use $z_i$ for $P_j$ with $j<b$, each vertex of $P_{j+1}$ was chosen using some $z_k$ with $k>i$. Since $z_k\le c_k\le c_{i+1}$, we have $P_{j+1}\subseteq\supp(c_{i+1})$. Let $Q$ be the complement of the candidate set in $V(D)$. Each $u\in Q$ has fewer than $|P_{j+1}|/2$ blue out-neighbours in $P_{j+1}$. Counting pairs $(u,v)\in Q\times P_{j+1}$ with $uv\notin E(D_2)$, each with weight $z_i(u)$, we obtain
\[
 \frac{|P_{j+1}|}{2}z_i(Q)\le\sum_{v\in P_{j+1}}\bigl(r-z_i(N_{D_2}^-(v))\bigr)\le\frac{r}{8}|P_{j+1}|.
\]
Thus $z_i(Q)\le r/4$, and the candidate set has $z_i$-weight at least $3r/4$.

Also $\sum_{i=1}^{2h}z_i\le c_1\le1$. Since $b\le h$ and $r\ge32m/h$, we have $2|S|-1\le2m+1<24m\le3r(2h-b)/4$. Hence Lemma \ref{lem:selection} with $t=2h$, $q=2|S|$, $g=b+1$ and $a=3r/4$ ensures that all the sets can be chosen.

We map the root of $S$ to any vertex of $P_0$ and embed the remaining levels in order of increasing depth. For $j<b$, each vertex of $P_j$ has at least $n_{j+1}$ blue out-neighbours in $P_{j+1}$. Before each choice at depth $j+1$, fewer than $n_{j+1}$ vertices of $P_{j+1}$ have been used. Thus we obtain a blue copy of $S$.
\end{proof}

\section{Proofs of Theorems \ref{thm:oriented} and \ref{thm-3}}\label{sec:upper}

To allow for the deletion of a colour, we prove a bound for both models with missing arcs.

Let $T_1,\ldots,T_k$ be nontrivial oriented trees, where $m_i=|T_i|-1$ and $\lambda_i=\ell(T_i)$ for $i\in[k]$. For $b\in\{1,2\}$ with $b\le k$, let
\[
 F_b=\max_{\substack{J\subseteq[k]\\ |J|=b}}\left(\sum_{i\in J}m_i\right)\prod_{i\notin J}\lambda_i
 \quad\text{and}\quad
 H_b=\max_{\substack{J\subseteq[k]\\ |J|=b-1}}\prod_{i\notin J}\lambda_i.
\]
An empty product is taken to be one. Let $C_k=2^{12k}k!$.

\begin{theorem}\label{thm:missing}
Let $b\in\{1,2\}$, $k\ge b$ and $d\ge0$. Let $G$ be a tournament of order $N$ if $b=1$ and $\bK_N$ if $b=2$. Suppose that $D$ is obtained from $G$ by deleting at most $d$ incoming and at most $d$ outgoing arcs at each vertex. If the arcs of $D$ admit a $k$-colouring containing no copy of $T_i$ in colour $i$ for any $i\in[k]$, then $N<C_k(F_b+dH_b)$.
\end{theorem}

\begin{proof}
We use induction on $k$, starting with $k=b$. Let $F=F_b$ and $H=H_b$ and suppose that $N\ge C_k(F+dH)$. Let $D_i$ be the spanning subdigraph of colour $i$ in a colouring as in the statement.

Since $F\ge\max_i m_i$ and $H\ge1$, we have $N\ge4d+2$. Thus $e(D)\ge\binom N2-dN\ge N^2/4$ and some colour $c$ has at least $N^2/(4k)$ arcs. As $N\ge16km_c$, Lemma \ref{lem:reduction} with parameter $N/(8k)$ yields a set $V'$ such that
\begin{equation}\label{eq:reduce}
 N'=|V'|\ge\frac{N}{8k}-m_c\ge\frac{N}{16k}\ge2^{12k-4}(k-1)!(F+dH)
\end{equation}
and $D_c[V']$ contains no copy of some nontrivial out-directed or in-directed subtree $R_c$ of $T_c$. Its height is at most $\lambda_c$. The bounds on missing arcs hold on every induced subdigraph.

\medskip
\noindent\textit{One colour in a tournament.}
Here $F=m_1$ and $H=\lambda_1$. By Corollary \ref{lem:sparse} and \eqref{eq:reduce}, there is a set $U\subseteq V'$ of size greater than $N'/(12\lambda_1)\ge(64/3)(m_1/\lambda_1+d)$ on which the maximum total degree is at most $6m_1/\lambda_1$. But each vertex has total degree at least $|U|-1-2d>6m_1/\lambda_1$, a contradiction.

\medskip
\noindent\textit{Two colours in a complete directed graph.}
Here $F=m_1+m_2$ and $H=\max\{\lambda_1,\lambda_2\}$. Let $c'$ be the other colour. Every nonempty induced subdigraph of $D_c[V']$ has a vertex of indegree or outdegree at most $m_c-1$, since otherwise we could embed $T_c$ greedily from any root. Successively delete such vertices. When $s$ vertices remain, the vertex deleted is incident with at least $s-1-d-(m_c-1)$ arcs of colour $c'$ in the same direction. Each arc is counted at most once. Summing over $s$ and using $N'\ge4(m_c+d)$, we obtain
\[
 e(D_{c'}[V'])\ge\binom{N'}2-(m_c-1+d)N'\ge (N')^2/4.
\]
Since $N'\ge16m_{c'}$, Lemma \ref{lem:reduction} with parameter $N'/8$ yields a set $V''\subseteq V'$ of size at least $N'/16$ on which colour $c'$ avoids some nontrivial out-directed or in-directed subtree $R_{c'}$ of $T_{c'}$. Colour $c$ still avoids $R_c$. With $m=\max\{m_1,m_2\}$ and $h=H$, we have $|V''|\ge N/512\ge2^{16}(F+dH)\ge256(m+hd)$ by \eqref{eq:reduce}, contrary to Lemma \ref{lem:two}.

\medskip
\noindent\textit{The induction step.}
Suppose that $k>b$. Apply Corollary \ref{lem:sparse} to $D_c[V']$ and $R_c$ with $m=m_c$ and $h=\lambda_c$. We obtain a set $U\subseteq V'$ with
\begin{equation}\label{eq:U}
 |U|>\frac{N'}{12\lambda_c}\ge\frac{N}{192k\lambda_c}
\end{equation}
on which the maximum total degree in colour $c$ is at most $6m_c/\lambda_c$. Delete all arcs of colour $c$ from $D[U]$. At each vertex at most $d'=d+6m_c/\lambda_c$ incoming arcs and at most $d'$ outgoing arcs of $G[U]$ are now missing.

Let $F'$ and $H'$ be the corresponding quantities for the $k-1$ remaining trees. We have
\begin{equation}\label{eq:parameters}
 \lambda_c F'\le F,\quad \lambda_c H'\le H
 \quad\text{and}\quad m_c H'\le F.
\end{equation}
The first two inequalities follow by restricting the maxima defining $F$ and $H$ to sets $J$ not containing $c$. For the third, adjoining $c$ to a set attaining $H'$ yields a term of $F$ at least $m_cH'$.

By \eqref{eq:U}, the induction hypothesis on $U$ with parameter $d'$ and \eqref{eq:parameters},
\[
 \begin{aligned}
 N&<192k\lambda_c|U|\\
  &<192k C_{k-1}\bigl(\lambda_c F'+d\lambda_c H'+6m_cH'\bigr)\\
  &\le192k C_{k-1}(7F+dH)\le C_k(F+dH),
 \end{aligned}
\]
where the last inequality follows from $192\cdot7=1344<2^{12}$ and $C_k=2^{12}k C_{k-1}$. This contradiction completes the proof.
\end{proof}

\begin{proof}[Proof of Theorems \ref{thm:oriented} and \ref{thm-3}]
Taking $d=0$ in Theorem \ref{thm:missing}, we obtain the two upper bounds, since $C_kF_1$ and $C_kF_2$ are integers. When $T_1=\cdots=T_k=T$, we have $F_1=(|T|-1)\ell(T)^{k-1}$ and, for $k\ge2$, $F_2=2(|T|-1)\ell(T)^{k-2}$. This proves both theorems.
\end{proof}

\section{Lower bounds}\label{sec:directed}

We use the construction of Gy\'arf\'as and Lehel \cite{Gyarfas} for tournaments, as in the proof of Theorem 1.2 in \cite{BLS}. For complete directed graphs, we use the vertex replacement in the proof of Proposition 3.23 in \cite{BLS}. The colouring between the parts is a variant of the one used by Alon \cite{Alon}.

\begin{proposition}\label{prop:lower}
Let $T_1,\ldots,T_k$ be nontrivial oriented trees with $m_i=|T_i|-1$ and $\lambda_i=\ell(T_i)$ for $i\in[k]$. Then $\rbjt{r}(T_1,\ldots,T_k)>F_1$ for $k\ge1$ and
\[
 \dbjt{r}(T_1,\ldots,T_k)\ge 1+\max_{p\in[k]}m_p\left\lceil\frac{\prod_{i\ne p}\lambda_i}{1+\sum_{i\ne p}(\lambda_i-1)}\right\rceil
\]
for $k\ge2$.
\end{proposition}

\begin{proof}
Fix $p\in[k]$. For each vector $x$ in a family $\mathcal A\subseteq\prod_{i\ne p}[\lambda_i]$, take a set $V_x$ of $m_p$ vertices, all these sets being pairwise disjoint. Colour all arcs within each $V_x$ with colour $p$. For an arc from $V_x$ to $V_y$ with $x\ne y$, choose a colour $i\ne p$ for which $x_i<y_i$.

Since $T_p$ is connected, a copy in colour $p$ would lie in a single $V_x$, which has only $m_p$ vertices. For $i\ne p$, the $i$th coordinate increases along every arc of colour $i$, so there is no directed path of length $\lambda_i$ and hence no copy of $T_i$ in colour $i$.

For tournaments, take the whole product and order the parts lexicographically. Orient all arcs between parts from the earlier to the later part and use the first coordinate in which the two vectors differ. Orient the arcs within each part arbitrarily. This yields $m_p\prod_{i\ne p}\lambda_i$ vertices, with just one part if $k=1$.

For complete directed graphs, take a largest family of vectors with the same coordinate sum. For distinct $x,y\in\mathcal A$ there are indices $i,j$ with $x_i<y_i$ and $y_j<x_j$, so both directions can be coloured. There are at most $1+\sum_{i\ne p}(\lambda_i-1)$ possible sums. The pigeonhole principle and maximization over $p$ now prove the bounds.
\end{proof}

For $T_1=\cdots=T_k=T$ and $\ell=\ell(T)$, the directed lower bound in Proposition \ref{prop:lower} is
\[
 1+(|T|-1)\left\lceil\frac{\ell^{k-1}}{1+(k-1)(\ell-1)}\right\rceil
 \ge 1+\frac{(|T|-1)\ell^{k-2}}{k-1}.
\]

To see that the asymmetric bound in Theorem \ref{thm-3} need not be tight up to a constant factor, let $T_1=T_2=S_m^+$ be the out-directed star with $m$ leaves and let $T_3=\dP_{\ell+1}$, where $m,\ell\ge1$. Then $F_2=2m\ell$, whereas $\dbjt{r}(S_m^+,S_m^+,\dP_{\ell+1})\le2m+\ell-1$. Indeed, in a $3$-colouring of $\bK_{2m+\ell-1}$ avoiding $S_m^+$ in the first two colours, each vertex has outdegree at least $\ell$ in colour $3$. The last vertex of a longest directed path in colour $3$ has all its out-neighbours in this colour on the path. Thus the path has at least $\ell$ edges. Taking $m=\ell$ and letting $m$ tend to infinity proves the assertion.

\section*{Declaration of competing interest.}
The authors declare that they have no known competing financial interests or personal relationships that could have appeared to influence the work reported in this paper.

\section*{Declaration of generative AI use.}
The authors used ChatGPT (GPT-6) to assist in discussing proof strategies, checking proofs and improving the exposition. It also assisted in checking the numerical estimates in the induction step. All mathematical arguments and conclusions included in the manuscript were carefully reviewed and independently verified by the authors, who take full responsibility for the content of the work.

\section*{\bf\Large Availability of Data and Materials}  
Not applicable.

\section*{Acknowledgments}
This research was supported by National Key R\&D Program of China under grant number 2024YFA1013900, NSFC under grant number 12471327, and Stability Support Program for Basic Research under grant number WZJC202601003.

\end{document}